\documentclass[12pt]{article}
\usepackage[utf8]{inputenc}
\usepackage[T1]{fontenc}
\usepackage[english]{babel}
\usepackage[a4paper,left=20mm,right=20mm,top=10mm,bottom=30mm,bindingoffset=0cm]{geometry}
\usepackage{amsmath}
\usepackage{amssymb}
\usepackage{amsthm}
\usepackage{indentfirst}
\usepackage[hidelinks]{hyperref}
\hypersetup{
    pdftitle={On a Lower Bound for the Least Prime in an Arithmetic Progression},
    pdfauthor={L. M. Shatunov}
}

\theoremstyle{plain}
\newtheorem{theorem}{Theorem}
\newtheorem{corollary}{Corollary}
\newtheorem{lemma}{Lemma}

\theoremstyle{remark}
\newtheorem*{remark}{Remark}

\title{On a Lower Bound for the Least Prime in an Arithmetic Progression}
\author{L. M. Shatunov}
\date{}

\begin{document}

    \maketitle

    \begin{abstract}
        Let $q\in\mathbb{N}$, $q\geq2$, and $a\in\mathbb{Z}$ with $\gcd(a,q)=1$, where $\mathbb{N}=\{1,2,\ldots\}$.
        Denote by $p(q,a)$ the least prime congruent to $a$ modulo $q$, and set
        $$
            P(q)=\max_{\substack{1\leq a<q\\\gcd(a,q)=1}}p(q,a).
        $$
        We prove that
        $$
            P(q)\gg\varphi(q)\log q\log\log q,
            \qquad \text{for }q\in\mathbb{N},\ q\to\infty,
        $$
        thereby proving Pomerance's conjecture. Furthermore, we establish
        $$
            P(q)\gg\varphi(q)
            \frac{\log q\,(\log\log q)^2\log\log\log\log q}
            {(\log\log\log q)^2}
        $$
        for almost all positive integers $q$, as well as for all sufficiently large moduli $q$ whose prime factors all exceed $\log q$. In particular, this bound holds for all sufficiently large prime moduli.
    \end{abstract}

    This paper is concerned with lower bounds for the least prime in an arithmetic progression. The bounds obtained for almost all positive integer moduli and for moduli whose prime factors all exceed $\log q$ improve upon the corresponding results of Ford, Green, Konyagin, Maynard and Tao~\cite{fgkmt} and of Li, Pratt and Shakan~\cite{lps}. The proofs are based on the anti-sieve method introduced by OpenAI~\cite{openai} and generalized by Radomskii~\cite{radomskii_additive}. In this paper, we adapt Radomskii's method to arithmetic progressions by controlling the loss of weighted mass caused by shifts that violate the coprimality condition on the first term and the common difference.

    The paper is organized as follows. In \S~1, we review the known results and state the main bounds. In \S~2, we outline the proof. In \S~3, we establish auxiliary lemmas, including a modification of Radomskii's anti-sieve and a lemma transferring a partial covering of an interval to an arithmetic progression. In \S~4, we prove the main theorems and their corollaries.

    \section{Introduction}

    Page references to preprints in this paper refer to the following arXiv versions: v3 of the paper by Ford, Green, Konyagin, Maynard and Tao~\cite{fgkmt}; v2 of the paper by Li, Pratt and Shakan~\cite{lps}; v2 of the paper by Kalmynin and Konyagin on a polynomial analogue of the Jacobsthal function~\cite{kalmynin_jacobsthal}; and v1 of Radomskii's paper~\cite{radomskii_romanoff} and v3 of his papers~\cite{radomskii_polynomial} and~\cite{radomskii_additive}.

    Let $\mathbb{P}$ denote the set of primes and let $\omega(q)$ denote the number of distinct prime factors of $q$. For $q\in\mathbb{N}$, $q\geq2$, and $a\in\mathbb{Z}$ with $\gcd(a,q)=1$, set
    $$
        p(q,a):=\min\{p\in\mathbb P\colon p\equiv a\pmod q\},
        \qquad
        P(q):=\max_{\substack{1\leq a<q\\\gcd(a,q)=1}}p(q,a).
    $$
    $$
    \text{We also write} \quad \log_1 x=\log x, \quad\log_{i+1}x=\log(\log_i x).
    $$
    We use Vinogradov's notation: $f\ll g$ and $g\gg f$ mean that $|f|\leq Cg$ for some positive constant $C$. We write $f\asymp g$ if both $f\ll g$ and $g\ll f$. All implied constants are absolute unless otherwise stated. The notation $\ll_\varepsilon$, $\gg_\varepsilon$ and $O_\varepsilon$ indicates that the implied constant depends on~$\varepsilon$.

    \bigskip

    Dirichlet's theorem~\cite[p.~45]{dirichlet} implies that $P(q)$ is finite, while the prime number theorem~\cite[\S~18, pp.~217--218]{hadamard}, \cite{vallee_poussin} yields the lower bound (see~\cite[\S~1, p.~2]{lps})
    $$
        P(q)\geq\Big(1+o(1)\Big)\varphi(q)\log q,
        \qquad \text{for } q\in\mathbb{N},\ q\to\infty,
    $$
    where $\varphi(q)=\#\{1\leq a\leq q:\gcd(a,q)=1\}$ is Euler's totient function.

    Earlier work on the least prime in an arithmetic progression includes contributions by Turán~\cite{turan}, Erdős~\cite{erdos}, Prachar~\cite{prachar}, Schinzel~\cite{schinzel}, and Wagstaff~\cite{wagstaff}.

In 1980, Pomerance~\cite[Theorem~2, p.~219]{pomerance} first proved the universal bound:
    $$
        P(q)\geq(e^\gamma+o(1))
        \varphi(q)\log q, \qquad \text{for } q \in \mathbb N, q \to \infty,
    $$
    where $\gamma$ is the Euler--Mascheroni constant. Furthermore, he observed \cite[p.~218]{pomerance} that a slight modification of the argument used by Hensley and Richards in the proof of Lemma 2~\cite[p.~381]{hensley_richards} yields
    \[
        \lim_{\substack{q\to\infty\\q\in\mathbb P}}
        \frac{P(q)}{\varphi(q)\log q}=+\infty.
    \]

    Pomerance~\cite[Theorem~3, p.~220]{pomerance} also proved that
    $$
    \text{if} \qquad \omega(q) \leq \exp\left(\frac{\log_2 q}{\log_3 q}\right)
    $$
    $$
        \text{then} \qquad
        P(q)\geq (e^\gamma + o(1))\varphi(q)\frac{\log q\log_2 q\log_4 q}{(\log_3 q)^2}.
    $$
    In particular, this bound holds for almost all positive integers $q$, as well as for all $q \in \mathbb P, \, q \to \infty$.
    
    In the same paper, Pomerance~\cite[p.~219]{pomerance} conjectured that
    $$
        \lim_{\substack{q\to\infty\\q\in\mathbb{N}}}
        \frac{P(q)}{\varphi(q)\log q}=+\infty.
    $$
    He regarded the case of primorials (products of the first several primes) as the most difficult.

    Using results on large gaps between primes, Ford, Green, Konyagin, Maynard and Tao~\cite[Corollary~1, p.~4]{fgkmt} obtained the following bound for all sufficiently large $q\in\mathbb{N}$ whose prime factors all exceed $\log q$:
    \begin{equation}\label{eq:previous}
        P(q)\gg q\frac{\log q\log_2 q\log_4 q}{\log_3 q},
        \qquad \substack{q\in\mathbb{N},\ q\to\infty,\\ 
        d>1,\ d\mid q\ \Rightarrow\ d>\log q.}
    \end{equation}
    Li, Pratt and Shakan~\cite[Theorem~1.1, p.~2]{lps} extended the bound~\eqref{eq:previous} to almost all positive integer moduli, replacing the factor $q$ by $\varphi(q)$:
    $$
        P(q)\gg\varphi(q)\frac{\log q\log_2 q\log_4 q}{\log_3 q},
        \qquad \text{for almost all } q\in\mathbb{N},\ q\to\infty.
    $$

    \bigskip

    In this paper, we prove the universal bound
    $$
        P(q)\gg\varphi(q)\log q\log_2 q,
        \qquad \text{for }q\in\mathbb{N},\ q\to\infty,
    $$
    which implies Pomerance's conjecture. Moreover, under the same restriction on $\omega(q)$ as in Theorem~1.1 of~\cite[p.~2]{lps}, we obtain the stronger bound
    $$
        P(q)\gg\varphi(q)\frac{\log q\,(\log_2 q)^2\log_4 q}{(\log_3 q)^2},
        \qquad \text{for almost all }q\in\mathbb{N},\ q\to\infty,
    $$
    and under the condition on the prime factors of $q$ in~\eqref{eq:previous}, we obtain
    $$
        P(q)\gg q\frac{\log q\,(\log_2 q)^2\log_4 q}{(\log_3 q)^2},
        \qquad \substack{q\in\mathbb{N},\ q\to\infty,\\
        d>1,\ d\mid q\ \Rightarrow\ d>\log q.}
    $$
    In particular, the latter bound holds for all sufficiently large prime moduli. The last two bounds imply that
    $$
        P(q)\geq\varphi(q)\log q\,(\log_2 q)^{2-o(1)},
        \qquad
        \substack{\text{for almost all }q\in\mathbb{N},\ q\to\infty,\\
                   \text{and also for }q\in\mathbb{N},\ q\to\infty, \
                   d>1,\ d\mid q\ \Rightarrow\ d>\log q.}
    $$
    
    \bigskip
    
    In the concluding remarks of~\cite[\S~10, p.~25]{lps}, Li, Pratt and Shakan suggested that a bound with this exponent of $\log_2 q$ might be obtained using the Hardy--Littlewood prime $k$-tuples conjecture. We establish it unconditionally for the indicated classes of moduli.

    \bigskip

    Methods for constructing large gaps were also developed by Kalmynin and Konyagin in their papers on a polynomial analogue of the Jacobsthal function ~\cite[Theorem~1, p.~3]{kalmynin_jacobsthal} and on large gaps between Romanoff numbers ~\cite[Theorems~1 and~2, p.~182]{kalmynin_romanoff}.

    In the work of OpenAI~\cite[Theorem~1.1 and Proposition~1.2, p.~1]{openai}, the bound on the largest gap between consecutive primes was improved using an anti-sieve method based on truncated products of divisor sums. Radomskii extended this method to problems concerning gaps between Romanoff numbers~\cite[Theorem~1.1, p.~2]{radomskii_romanoff}, consecutive composite values of polynomials~\cite[Theorem~1.1, p.~2]{radomskii_polynomial}, and additive complements to the primes~\cite[Theorems~1.1 and~1.2, p.~2]{radomskii_additive}.

    In this paper, we derive from Radomskii's anti-sieve Lemma~\ref{lem:cover}, which transfers a partial covering of an interval to an arithmetic progression in a reduced residue class. The main bounds follow from this lemma by using different preliminary coverings.

    \section{Outline of the Proof}

    To obtain a lower bound for $P(q)$, it suffices to construct an arithmetic progression
    \[
        a,\ a+q,\ \ldots,\ a+(H-1)q,
    \]
    all of whose terms are composite, with $1\leq a<q$ and $\gcd(a,q)=1$. Then
    \[
        P(q)\geq p(q,a)\geq a+Hq>qH.
    \]
    
    Consider the set of indices $k\in\{1,\ldots,H\}$ corresponding to the terms $a+(k-1)q$. Since $\gcd(a,q)=1$, no term of the progression is divisible by a prime factor of $q$.
    
    For each prime $p$ such that $\neg \, p \mid q$, we shall choose a residue class $r_p$.
    $$
        \text{If} \quad
        k\equiv r_p\pmod p \quad \text{and} \quad
        a\equiv q(1-r_p)\pmod p,
        \qquad \text{then } 
        p\mid a+(k-1)q.
    $$
    
    Thus, we aim to choose the residue classes $r_p$ so that every index $k\in\{1,\ldots,H\}$ belongs to at least one of the chosen classes.

    The idea of the proof is to express the first term of the progression in the form
    $$
        a=b+Qt, \qquad
        \text{where}\quad Q=\prod_{p\leq x}p, \quad x = \frac{2}{5} \log q
    $$
    By choosing $b$, we ensure that some terms of the progression are divisible by primes not exceeding $x$, while the choice of $t$ ensures that the remaining terms are divisible by primes in $(x^6,y]$.
    
    \medskip
    
    In the refined construction, we first choose the zero residue classes for $p\leq w, \, \neg \, p \mid q$ and $z<p\leq x, \, \neg \, p \mid q$. Lemma~\ref{lem:rankin} bounds the cardinality of the set $A$ of the remaining uncovered indices.
    
    Next, for $w<p\leq z, \, \neg \, p \mid q$, we choose residue classes independently and uniformly at random. Lemma~\ref{lem:cover} gives a sufficient condition on $A$ under which the cardinality of the set $S \subseteq A$ of indices remaining uncovered after the second stage is small enough to apply the anti-sieve, namely $|S| \leq \eta x$ for some absolute constant $\eta > 0$.
    
    By the Chinese remainder theorem, we choose an integer $b$ satisfying
    $$
        b\equiv
        \begin{cases}
            q(1-r_p)\pmod p,& \neg \, p \mid q,\\
            1\pmod p,&p\mid q,
        \end{cases}
        \qquad p\leq x.
    $$
    This realizes all the chosen residue classes and ensures that $\gcd(b,\gcd(q,Q))=1$, as required for the subsequent choice of $t$ satisfying $\gcd(b+Qt,q)=1$.
    
    \medskip
    
    Since $Q$ is divisible by every prime $p\leq x$, a shift by $Qt$ preserves the covering already obtained. Lemma~\ref{lem:antisieve} allows us to choose $t$ so that all remaining terms are divisible by primes in $(x^6,y]$ and the condition $\gcd(b+Qt,q)=1$ is satisfied.
    
    \medskip
    
    Thus, the problem reduces to choosing the covering parameters so as to maximize $H$. Lemmas~\ref{lem:large-divisors}--\ref{lem:mertens} provide the necessary auxiliary estimates.

    \section{Lemmas}

    Throughout the remainder of the paper, $q\in\mathbb N$, $q\geq2$, and
    $$
        x=\frac25\log q,\qquad
        Q=\prod_{p\leq x}p,\qquad
        y=\exp\left(\frac{x}{(\log x)^5}\right).
    $$
    All asymptotic relations are understood as $q\to\infty$, unless otherwise stated. All sums and products over $p$ and $\ell$ are taken over primes.

    \begin{lemma}\label{lem:large-divisors}
        We have the bound
        \[
            \sum_{p\mid q,\ p>x}\frac1p\ll\frac1{\log x}.
        \]
    \end{lemma}

    \begin{proof}
        We have
        $$
            \sum_{p\mid q,\ p>x}\frac1p
            \leq\sum_{p\mid q,\ p>x}\frac{\log p}{x\log x}
            \leq\frac{\log q}{x\log x}
            \ll\frac1{\log x}.
        $$
    \end{proof}

    \begin{lemma}\label{lem:omega}
        We have $\omega(q)\ll x$.
    \end{lemma}
    
    \begin{proof}
        By the definition of $\omega(q)$, we have
        $$
            q\geq\prod_{p\mid q}p\geq 2^{\omega(q)}
            \qquad
            \Rightarrow
            \qquad
            \omega(q)\leq\frac{\log q}{\log 2}
            =\frac{5x}{2\log 2}\ll x.
        $$
    \end{proof}

    \begin{lemma}\label{lem:phi}
        We have the bound
        \[
            \frac{\varphi(q)}q\gg\frac{1}{\log x}.
        \]
    \end{lemma}

    \begin{proof}
        By Mertens' third theorem~\cite{mertens},
        $$
            \prod_{p\leq x}\left(1-\frac1p\right)
            \sim\frac{e^{-\gamma}}{\log x},
            \qquad x\to\infty,
        $$
        where $\gamma$ is the Euler--Mascheroni constant.
        Using $\prod\limits_{i=1}^n(1 - a_i) \geq 1 - \sum\limits_{i=1}^n a_i$ for $a_i \in [0, 1]$ and applying Lemma~\ref{lem:large-divisors}, we obtain
        $$
            \frac{\varphi(q)}q
            =\prod_{p\mid q}\left(1-\frac1p\right)
            \geq
            \left(1-\sum_{p\mid q,\ p>x}\frac1p\right)\prod_{p\leq x}\left(1-\frac1p\right)
            =\frac{e^{-\gamma}}{\log x}
            \left(1+o(1)\right)
            \gg\frac1{\log x}. 
        $$
    \end{proof}

    \begin{lemma}\label{lem:mertens}
        For any $U, V \in \mathbb R$ satisfying $2\leq U<V$, we have
        \[
            \prod_{\substack{U<p\leq V\\ \neg \, p \mid q}}
            \left(1-\frac1p\right)
            \asymp
            \frac{\log U}{\log V}
            \prod_{\substack{U<p\leq V\\ p\mid q}}
            \left(1-\frac1p\right)^{-1}.
        \]
        If, in addition, $U \to \infty$, then $\asymp$ may be replaced by $\sim$.
    \end{lemma}

    \begin{proof}
        We have
        $$
            \prod_{\substack{U<p\leq V\\ \neg \, p \mid q}}
            \left(1-\frac1p\right)
            =
            \prod_{U<p\leq V}
            \left(1-\frac1p\right) \prod_{\substack{U<p\leq V\\ p\mid q}}
            \left(1-\frac1p\right)^{-1}
            =
            \frac{\displaystyle\prod_{p\leq V}
            \left(1-\frac1p\right)}
            {\displaystyle\prod_{p\leq U}
            \left(1-\frac1p\right)}
            \prod_{\substack{U<p\leq V\\ p\mid q}}
            \left(1-\frac1p\right)^{-1}.
        $$
        The desired result then follows from Mertens' theorem.
    \end{proof}

    \begin{lemma}\label{lem:antisieve}
        There exists a constant $\eta>0$ with the following property.
        
        Let $q$ be sufficiently large. Choose $b\in\mathbb{Z}$ such that $\gcd(b,\gcd(q,Q))=1$. Let $s_1,\ldots,s_k$ be distinct nonnegative multiples of $q$ not exceeding $e^{3x} = q^{6/5}$, with $2\leq k\leq\eta x$.

        \medskip
        
        Then there exists an integer $1\leq t\leq e^x$ such that $\gcd(b+Qt,q)=1$ and each integer $b+Qt+s_i$ is divisible by a prime in the interval $(x^6, \, y]$.
    \end{lemma}

    \begin{remark}
        This lemma is a modification of Radomskii's Lemma~3.1 (\S~3, p.~4) \cite{radomskii_additive}. In our setting, we impose the additional conditions $k \geq 2$, $s_i\in q\mathbb Z_{\geq0}$ and $\gcd(b,\gcd(q,Q)) = 1$. In turn, we obtain an additional condition on $t$, namely
        $\gcd(b+Qt,q)=1$. 
    \end{remark}

    \begin{proof}
        All asymptotic estimates are taken as $q \to \infty$, or equivalently as $x \to \infty$.

        \bigskip
    
        The main task is to exclude the values of $t$
        for which $\gcd(b+Qt,q)>1$.
    
        Suppose that $\gcd(b+Qt,q)>1$ for some $t$. Then there exists a prime $\ell$ dividing both $q$ and $b+Qt$. If $\ell \leq x$, then $\ell \mid Q$. But then $\ell \mid \gcd(q,Q)$, and the condition $\gcd(b,\gcd(q,Q))=1$ implies $\neg \, \ell \mid b$, whence $\neg \, \ell \mid b+Qt$ for every $t$. This is a contradiction. Hence $\ell>x$.
    
        \bigskip
        
        For each such $\ell$, we have $\gcd(\ell,Q) = 1$, so $Q$ is invertible modulo $\ell$. Thus,
        $$
        \ell\mid b+Qt \qquad \Leftrightarrow \qquad t \equiv -bQ^{-1} \pmod \ell.
        $$

        \bigskip

        Fix the constant $\eta$ from Lemma~3.1 (\S~3, p.~4). In the notation of \S~3.1 (p.~4), set
        $$
            \Delta=\prod_{i<j}|s_i-s_j|,
            \qquad
            P_*=\prod_{\substack{x^6<p\leq y\\\neg \, p \mid \Delta}}p;
        $$
        $$
            L_i(t)=b+Qt+s_i, \qquad
            D=e^{x/4},\qquad 
            T=\lfloor e^x\rfloor.
        $$
        We have $\gcd(P_*,Q)=1$. Since all the $s_i$ are multiples of $q$ and $k \geq 2$, we have $q\mid\Delta$, and hence $\gcd(P_*,q)=1$. We also have $\ell \mid q \mid \Delta$, whence $\gcd(\ell,P_*)=1$.
        
        Consider the quantities introduced by Radomskii in (3.11) and immediately preceding that formula (\S~3.4, p.~13):
        $$
            w(t) = R(t)^2, \qquad
            S_1=\frac1T\sum_{t=1}^T w(t), \qquad S_2 = \frac1T\sum_{t=1}^T w(t)\sum\limits_{i = 1}^{k} \mathbf{1}_{\gcd(L_i(t),P_*)=1}.
        $$
        $$
        \text{We also define} \qquad
        S_3 = \dfrac{1}{T} \sum\limits_{\substack{1 \leq t \leq T\\\gcd(b + Qt,q) > 1}} w(t).
        $$

        The quantity $w(t)$ is a nonnegative weight assigned to each integer $t\in[1,T]$. Thus, $S_1$ is the total normalized weighted mass of all the values of $t$ under consideration, $S_2$ is the weighted mass of the uncovered forms $L_i(t)$, counted with their multiplicity for each $t$, and $S_3$ is the weighted mass of those $t$ for which the condition $\gcd(b+Qt,q)=1$ fails.
        
        Radomskii's proof establishes the inequality $S_2<S_1$, which guarantees the existence of a value of $t$ for which all the forms $L_i(t)$ have
        prime factors dividing $P_*$.
        
        To prove our lemma, it suffices to establish the stronger inequality
        \[
            S_2+S_3<S_1.
        \]
        Indeed, there then exists a value of $t$ for which both of the following conditions hold:
        \[
            \gcd(b+Qt,q)=1,\qquad
            \gcd(L_i(t),P_*)>1\quad (1\leq i\leq k).
        \]

        In the final part of the proof of Lemma~3.1 (\S~3.7, p.~27), Radomskii deduces from Lemmas~3.8 and~3.9 the estimates
        \[
            S_1\geq\frac{A^k}{2}\geq\frac12,
            \qquad
            S_2=o(S_1),
        \]
        uniformly in $b$ and in the shifts $s_1,\ldots,s_k$ satisfying the hypotheses of the lemma, where $A$ is the quantity defined by Radomskii in \S~3.2, p.~9, and $A\geq1$.
        
        Thus, to prove the inequality $S_2+S_3<S_1$, it suffices to establish
        \[
            S_3=o(S_1).
        \]
    
        In the proof of Lemma~3.6 (\S~3.4, pp.~15--16), Radomskii obtains the expansion
        \[
            w(t)=
            \sum_{\mathbf d,\mathbf e\in\mathcal D_k}
            \lambda_{\mathbf d}\lambda_{\mathbf e}
            \, J_{\mathbf d}(t)J_{\mathbf e}(t),
        \]
        where each product $J_{\mathbf d}(t)J_{\mathbf e}(t)$ is either identically zero or the indicator function of a single residue class $t \equiv r \pmod m$, with $m\mid P_*$ (Radomskii denotes the modulus by $q$ and the residue class by $a$). Moreover, it follows from (3.14) (p.~15) that
        \[
            \sum_{\mathbf d,\mathbf e\in\mathcal D_k}
            |\lambda_{\mathbf d}\lambda_{\mathbf e}|
            = 
            \left(\sum\limits_{\mathbf d \in \mathcal{D}_k}|\lambda_\mathbf{d}| \right)^2
            \leq D^3.
        \]
    
        Fix a prime $\ell\mid q$, $\ell>x$. Since $\gcd(\ell,P_*)=1$, for each $m\mid P_*$ the Chinese remainder theorem implies that the system of congruences
        $$
            t\equiv r\pmod m,\qquad
            t\equiv-bQ^{-1}\pmod\ell
        $$
        defines a single residue class modulo $m\ell$.
        Consequently,
        $$
            \sum_{\substack{1\leq t\leq T\\
                            \ell\mid b+Qt}}
            \mathbf 1_{t\equiv r\pmod m}
            =
            \frac{T}{m\ell}+O(1)
            =
            \frac1\ell\sum_{t=1}^T
            \mathbf 1_{t\equiv r\pmod m}+O(1).
        $$

        Summing the weights over all $t$ for which $\ell\mid b+Qt$, we obtain
        $$
            \frac1T
            \sum_{\substack{1\leq t\leq T\\\ell\mid b+Qt}}w(t)
            =
            \frac1T
            \sum_{\mathbf d,\mathbf e\in\mathcal D_k}
            \lambda_{\mathbf d}\lambda_{\mathbf e}
            \sum_{\substack{1\leq t\leq T\\\ell\mid b+Qt}}
            J_{\mathbf d}(t)J_{\mathbf e}(t)=
        $$
        $$
            \frac1{T\ell}
            \sum_{\mathbf d,\mathbf e\in\mathcal D_k}
            \lambda_{\mathbf d}\lambda_{\mathbf e}
            \sum_{t=1}^T J_{\mathbf d}(t)J_{\mathbf e}(t)
            +O\left(\frac{D^3}{T}\right)
            =
            \frac1{T\ell}\sum_{t=1}^T w(t)
            +O\left(\frac{D^3}{T}\right)
            =
            \frac{S_1}{\ell}+O\left(\frac{D^3}{T}\right).
        $$

        The first inequality below follows from the nonnegativity of $w(t)$ and the fact that every $t$ with $\gcd(b+Qt,q)>1$ is counted at least once on the right-hand side.
        $$
            S_3
            \leq
            \sum_{\substack{\ell\mid q\\\ell>x}}
            \frac1T
            \sum_{\substack{1\leq t\leq T\\
                            \ell\mid b+Qt}}w(t)
            =
            S_1\sum_{\substack{\ell\mid q\\\ell>x}}
            \frac1\ell
            +O\left(\frac{\omega(q)D^3}{T}\right)
            \ll
            \frac{S_1}{\log x}+xe^{-x/4}
            =o(S_1),
        $$
        by Lemmas~\ref{lem:large-divisors} and~\ref{lem:omega} and the inequality $S_1\geq1/2$.

        Thus, for sufficiently large $x$,
        $$
            S_2+S_3=o(S_1)<S_1.
        $$
        Consequently, there exists an integer $1\leq t\leq T$
        for which both conditions hold:
        $$
            \gcd(b+Qt,q)=1,\qquad
            \gcd(L_i(t),P_*)>1 \quad (1\leq i\leq k).
        $$
        By the definition of $P_*$, each integer $L_i(t)$ is divisible by a prime in the interval $(x^6,y]$.
    \end{proof}

    For the rest of the paper, fix the constant $\eta$ from Lemma~\ref{lem:antisieve}.

    \begin{lemma}\label{lem:cover}
        Let $q$ be sufficiently large and let $H\in\mathbb{N}$, $H\leq x(\log x)^2$. Partition the set of primes $p\leq x$, $\neg \, p \mid q$, into two disjoint sets $\mathcal P$ and $\mathcal R$. Suppose that residue classes have been chosen modulo the primes in $\mathcal P$, leaving a set $A\subseteq\{1,\ldots,H\}$ uncovered.
        $$
            \text{If} \quad
            |A|\prod_{p\in\mathcal R}\left(1-\frac1p\right)\leq\eta x, \qquad \text{then } P(q) > qH.
        $$
    \end{lemma}

    \begin{proof}
        Now, for each prime $p\in\mathcal R$, choose a residue class independently and uniformly at random. Let $S$ be the set of integers remaining uncovered after this second stage, so that $S \subseteq A$.
        
        Since for each $p$ we choose the residue class $r_p$ uniformly from $0, \ldots, p - 1$, we have $\Pr\Big(n \equiv r_p \pmod p\Big) = \dfrac{1}{p}$, and hence $\Pr(n \text{ is not covered modulo } p) = 1 - \dfrac{1}{p}$ and
        $$
            \mathbb E|S| = \sum\limits_{n \in A} \Pr(n \in S) =|A|\prod_{p\in\mathcal R}\left(1-\frac1p\right)\leq\eta x.
        $$
        It follows that there exist residue classes $r_p$ modulo all primes $p\leq x$, $\neg \, p \mid q$, such that $|S|\leq\eta x$.

        \medskip

        By the Chinese remainder theorem, choose an integer $b\in[q/2,q/2+Q)$ satisfying the congruences
        $$
            b\equiv\begin{cases}
                q(1-r_p)\pmod p,& \neg \, p \mid q,\\
                1\pmod p,& p\mid q,
            \end{cases}
            \qquad p\leq x,\quad p\in\mathbb{P}.
        $$
        Then $\gcd(b,\gcd(q,Q))=1$, and for any integer $t$, all the integers $b+Qt+(n-1)q$, $n\in\{1,\ldots,H\}\setminus S$, have a prime factor $p\leq x$.

        Consider the set of shifts $\{(n-1)q:n\in S\}$. If $|S|<2$, extend the set of shifts to two elements by choosing additional distinct nonnegative multiples of $q$ not exceeding $e^{3x}$.

        Since $Hq<e^{3x}$ and $\eta x\geq2$ for sufficiently large $q$, apply Lemma~\ref{lem:antisieve} to the resulting set of shifts. We obtain an integer $1\leq t\leq e^x$ such that $\gcd(b+Qt,q)=1$ and the remaining integers have a prime factor not exceeding $y$.

        Set $a=b+Qt$. By the prime number theorem \cite{hadamard,vallee_poussin}, $\log Q=(1+o(1))x$, so
        $$
            Qe^x=q^{4/5+o(1)}=o(q),
            \qquad y=q^{o(1)}=o(q).
        $$
        We have $\gcd(a,q) = 1$ and
        $$
        \dfrac{q}{2}\leq a = b + Qt < \dfrac{q}{2} + Q + Qe^x<q
        $$
        Each integer $a+jq$, $0\leq j<H$, has a prime factor not exceeding $\max(x,y) < \dfrac{q}{2}$ and is therefore composite. Thus, $P(q)\geq p(q,a)\geq a+Hq>qH$.
    \end{proof}

    \begin{lemma}\label{lem:rankin}
        Let $q$ be sufficiently large. Choose $H\in\mathbb N$ and $w, z \in \mathbb{R}$ satisfying $H<x^2$ and $\max(2,H/x)<w<z<x$. Let $A$ denote the set of integers in $\{1,\ldots,H\}$ not covered by the zero residue classes modulo the primes $p$ in the ranges $p\leq w$ and $z<p\leq x$ for which $\neg \, p \mid q$. Then
        $$
            |A|\leq \Psi(H,z)+H\sum_{\substack{z<p\leq x\\p\mid q}}\frac1p+
            (1+o(1))\frac{H}{\log x}
            \prod_{\substack{p\leq w\\p\mid q}}\left(1-\frac1p\right)^{-1},
        $$
        where $\Psi(H,z)$ is the number of $z$-smooth positive integers up to $H$, that is, integers all of whose prime factors are at most $z$, and the term $o(1)$ is uniform in $H,w,z$.
    \end{lemma}

    \begin{proof}
        We use the Erd\H{o}s--Rankin construction in the form developed by Li, Pratt and Shakan~\cite[\S~6, pp.~10--11]{lps}. As in the first stage of the covering (\textit{Stage 1}, p.~10) and the subsequent decomposition into the sets $\mathcal{ZS}$, $\mathcal{ZR}$ and $\mathcal{MQ}$ (p.~11), each uncovered integer $n\in\{1,\ldots,H\}$ is either $z$-smooth, or divisible by a prime $p\mid q$ in $(z,x]$, or of the form $n=mr$, where $r>x$ is prime, $m\leq H/x<w$, and every prime factor of $m$ divides $q$.

        Indeed, $n = 1$ is $z$-smooth, and for an uncovered integer $n > 1$ it suffices to consider its largest prime factor $r$. The cases $r \leq z$, $z < r \leq x$ and $r > x$ correspond to the three types of integers described above.

        Denote the numbers of integers of the first and second types by $N_1$ and $N_2$, respectively.
        $$
            N_1 \leq \Psi(H,z),\qquad
            N_2 \leq \sum_{\substack{z<p\leq x\\p\mid q}}
            \left\lfloor\frac Hp\right\rfloor
            \leq H\sum_{\substack{z<p\leq x\\p\mid q}}\frac1p.
        $$

        Since $H<x^2$, the representation of an integer of the third type in the form $n=mr$, where $r>x$ is prime, is unique. Let $\pi(x)$ denote the number of primes not exceeding $x$. By the prime number theorem~\cite{hadamard,vallee_poussin}, for $H/m\geq x$ we have, uniformly in $m$,
        $$
            \pi(H/m)\leq (1+o(1))\frac{H}{m\log(H/m)}
            \leq (1+o(1))\frac{H}{m\log x},
        $$
        where the term $o(1)$ may be chosen to depend only on $x$. The number $N_3$ of integers of the third type then satisfies
        $$
        N_3=\sum_{\substack{m\leq H/x\\p\mid m\Rightarrow p\mid q}}\#\left\{r\in\mathbb P:x<r\leq\frac Hm\right\} = \sum_{\substack{m\leq H/x\\p\mid m\Rightarrow p\mid q}} \Big(\pi(H/m) - \pi(x)\Big) \leq \sum_{\substack{m\leq H/x\\p\mid m\Rightarrow p\mid q}}
        \pi(H/m) \leq
        $$
        $$
        (1+o(1))\frac{H}{\log x}
        \sum_{\substack{m\leq H/x\\p\mid m\Rightarrow p\mid q}}
        \frac1m
        \leq (1+o(1))\frac{H}{\log x}
        \sum_{\substack{m\in \mathbb N \\p\mid m\Rightarrow (p\mid q \text{ and } p \leq w)}}
        \frac1m
        =
        $$
        $$
        (1+o(1))\frac{H}{\log x}
        \prod_{\substack{p\leq w\\p\mid q}}
        \left(\sum_{j=0}^{\infty}\frac1{p^j}\right)
        =
        (1+o(1))\frac{H}{\log x}
        \prod_{\substack{p\leq w\\p\mid q}}
        \left(1-\frac1p\right)^{-1}.
        $$
        
        Combining the three estimates gives the desired inequality.
    \end{proof}

    \section{Main Results}

    \begin{theorem}\label{thm:universal}
        We have the bound
        $$
            P(q)\gg\varphi(q)\log q\log_2 q,
            \qquad \text{for }q\in\mathbb{N},\ q\to\infty.
        $$
    \end{theorem}

    \begin{proof}
        Set
        $$
            H=\left\lfloor \eta\frac{\varphi(q)}{q}x\log x\right\rfloor.
        $$
        By Lemma~\ref{lem:phi}, for sufficiently large $q$ we have
        $$
            \eta x\ll H\ll \eta x(\log x) \quad \Rightarrow \quad H \to \infty.
        $$
    
        Apply Lemma~\ref{lem:cover} with $\mathcal P=\varnothing$, $A=\{1,\ldots,H\}$ and $\mathcal R=\{p\in\mathbb P:p\leq x,\ \neg \, p \mid q\}$. By Mertens' third theorem~\cite{mertens}, we have
        $$
            |A|\prod_{p\in\mathcal R}\left(1-\frac1p\right)
            =
            H\prod_{p\leq x}\left(1-\frac1p\right)
            \prod_{\substack{p\leq x\\p\mid q}}
            \left(1-\frac1p\right)^{-1}
            \leq
        $$
        $$
            H\, \frac{e^{-\gamma}+o(1)}{\log x} \,
            \frac q{\varphi(q)}
            \leq
            (e^{-\gamma}+o(1))\eta x
            <\eta x
        $$
        for sufficiently large $q$, since $e^{-\gamma}<1$. Thus, the hypothesis of the lemma is satisfied, and hence
        $P(q)>qH\gg\varphi(q)\log q\log_2 q$.
    \end{proof}

    \begin{corollary}[Pomerance's conjecture]\label{cor:pomerance}
        We have
        $$
            \lim_{\substack{q\to\infty\\q\in\mathbb{N}}}
            \frac{P(q)}{\varphi(q)\log q}=+\infty.
        $$
    \end{corollary}

    \begin{proof}
        This follows immediately from Theorem~\ref{thm:universal}, since $\log_2 q\to\infty$.
    \end{proof}

    \begin{theorem}\label{thm:general}
        For any fixed $\varepsilon\in(0,1/2)$ and $q\in\mathbb N$, $q\to\infty$,
        $$
            \text{if} \qquad
            \omega(q)\leq\exp\left(\left(1/2-\varepsilon\right)
                 \frac{\log_2 q\log_4 q}{\log_3 q}\right)
            \qquad
            \text{or}
            \qquad
            d>1,\ d\mid q\ \Rightarrow\ d>\log q,
        $$
        $$
            \text{then} \qquad
            P(q)\gg_{\varepsilon}\varphi(q)
            \frac{\log q\,(\log_2 q)^2\log_4 q}{(\log_3 q)^2}.
        $$
    \end{theorem}

    \begin{proof}
        Set
        $$
            H=\left\lfloor \frac{(1-\varepsilon)\eta}{8}\frac{\varphi(q)}q
            \frac{x(\log x)^2\log_3 x}{(\log_2 x)^2}\right\rfloor.
        $$
        Lemma~\ref{lem:phi} implies that $\log H=(1+o(1))\log x$.
        Set
        $$
            w=(\log x)^2,\qquad
            z=\exp\left(\frac{1-\varepsilon}{2} \,
                   \frac{\log x\log_3 x}{\log_2 x}\right).
        $$
        For sufficiently large $q$, we have $\max(2,H/x)<w<z<x$ and $H\leq x(\log x)^2<x^2$. Let $\mathcal P$ denote the set of primes $p$ in the ranges $p\leq w$ and $z<p\leq x$ for which $\neg \, p \mid q$, and let $\mathcal R$ denote the set $\{p\in\mathbb P:w<p\leq z,\ \neg \, p \mid q\}$. Choose the zero residue classes modulo the primes in $\mathcal P$ and denote the set of remaining integers by $A$.

        By Lemma~\ref{lem:rankin}, we have
        $$
            |A|\leq \Psi(H,z)+H\sum_{\substack{z<p\leq x\\p\mid q}}\frac1p+
            (1+o(1))\frac{H}{\log x}
            \prod_{\substack{p\leq w\\p\mid q}}
            \left(1-\frac1p\right)^{-1}.
        $$
        Multiply both sides by $\displaystyle\prod_{p\in\mathcal R}\left(1-\frac1p\right)$. Since this product is at most $1$, we have
        $$
            |A|\prod_{p\in\mathcal R}\left(1-\frac1p\right)
            \leq \Psi(H,z)+H\sum_{\substack{z<p\leq x\\p\mid q}}\frac1p+
            (1+o(1))\frac{H}{\log x}
            \prod_{\substack{p\leq w\\p\mid q}}
            \left(1-\frac1p\right)^{-1}
            \prod_{p\in\mathcal R}\left(1-\frac1p\right).
        $$
        By Lemma~\ref{lem:mertens} with $U=w$, $V=z$, we have
        $$
            \prod_{p\in\mathcal R}\left(1-\frac1p\right)
            \sim
            \frac{\log w}{\log z}
            \prod_{\substack{w<p\leq z\\p\mid q}}
            \left(1-\frac1p\right)^{-1}.
        $$
        Moreover,
        $$
            \prod_{\substack{p\leq w\\p\mid q}}
            \left(1-\frac1p\right)^{-1}
            \prod_{\substack{w<p\leq z\\p\mid q}}
            \left(1-\frac1p\right)^{-1}
            =
            \prod_{\substack{p\leq z\\p\mid q}}
            \left(1-\frac1p\right)^{-1}
            \leq
            \prod_{p\mid q}\left(1-\frac1p\right)^{-1}
            =\frac q{\varphi(q)}.
        $$
        Consequently,
        \begin{equation}\label{eq:expect}
            |A|\prod_{p\in\mathcal R}\left(1-\frac1p\right)
            \leq \Psi(H,z)+H\sum_{\substack{z<p\leq x\\p\mid q}}\frac1p
               +(1+o(1))\frac{H}{\log x}\frac{\log w}{\log z}\frac q{\varphi(q)}.
        \end{equation}
        Put $u=\log H/\log z$. By our choice of $z$ and the relation $\log H\sim\log x$, we have
        $$
            u\sim\frac{2}{1-\varepsilon} \,
            \frac{\log_2 x}{\log_3 x},
            \qquad
            u\log u\sim\frac{2}{1-\varepsilon} \, \log_2 x.
        $$
        In particular, for sufficiently large $q$, we have $z\geq2$ and $1\leq u\leq\exp((\log z)^{1/2})$.
        
        Applying the estimate for smooth numbers \cite[Theorem~1.1, p.~415; Corollary~2.3, p.~424]{hildebrand_tenenbaum}, we obtain
        $$
            \Psi(H,z)\ll H\exp\left(
            -u\log u+O(u\log\log(u+2))
            \right)
            =H(\log x)^{-2/(1-\varepsilon)+o(1)}
            =o(x),
        $$
        since $H\leq x(\log x)^2$.
        
        If the first hypothesis of the theorem holds, then by the bound on $\omega(q)$ and the relation
        $$
        \dfrac{\log_2 q\log_4 q}{\log_3 q}=(1+o(1)) \dfrac{\log x\log_3 x}{\log_2 x}
        $$
        we obtain
        $$
            H\sum_{\substack{z<p\leq x\\p\mid q}}\frac1p
            \leq H\sum_{\substack{z<p\leq x\\p\mid q}}\frac1z
            \leq H\frac{\omega(q)}z\leq
            H\exp\left(\left(-\frac{\varepsilon}{2}+o(1)\right)
            \frac{\log x\log_3 x}{\log_2 x}\right)=o(x).
        $$
        If the second hypothesis of the theorem holds, then, since $z<x<\log q$, we have
        $$
            H\sum_{\substack{z<p\leq x\\p\mid q}}\frac1p=0.
        $$
        Thus, in both cases, the second term on the right-hand side of~\eqref{eq:expect} is $o(x)$. Finally, by our choice of $H,w,z$, we have
        $$
            \frac{H}{\log x}\frac{\log w}{\log z}\frac q{\varphi(q)}
            \leq
            \frac{(1-\varepsilon)\eta}{8}
            \frac{x(\log x)^2\log_3 x}{(\log_2 x)^2}
            \frac{1}{\log x}
            \frac{2\log_2 x}{\dfrac{1-\varepsilon}{2}\dfrac{\log x\log_3 x}{\log_2 x}}
            =\frac{\eta x}{2}.
        $$
        Consequently, it follows from~\eqref{eq:expect} that
        $$
            |A|\prod_{p\in\mathcal R}\left(1-\frac1p\right)
            \leq \frac{\eta x}{2}+o(x)<\eta x
        $$
        for sufficiently large $q$. Thus, the hypothesis of Lemma~\ref{lem:cover} is satisfied, and hence
        $$
            P(q)>qH\gg_{\varepsilon}\varphi(q)
            \frac{\log q\,(\log_2 q)^2\log_4 q}{(\log_3 q)^2}.
        $$
    \end{proof}

    \begin{corollary}\label{cor:density}
        We have the bound
        $$
            P(q)\gg\varphi(q)\frac{\log q\,(\log_2 q)^2\log_4 q}{(\log_3 q)^2},
            \qquad \substack{\text{for almost all }q\in\mathbb N,\ q\to\infty,\\
                           \text{and also for }q\in\mathbb N,\ q\to\infty,\\
                           d>1,\ d\mid q\ \Rightarrow\ d>\log q.}
        $$
    \end{corollary}

    \begin{proof}
        Fix $\varepsilon=1/4$. We show that the hypothesis of Theorem~\ref{thm:general} holds for almost all positive integers $q$.
    
        By Mertens' second theorem \cite{mertens}, we have
        $$
            \sum_{q\leq X}\omega(q)
            =
            \sum_{p\leq X}\left\lfloor\frac Xp\right\rfloor
            \leq
            X\sum_{p\leq X}\frac1p
            \ll X\log_2 X.
        $$
    
        Then, by Markov's inequality,
        $$
            \#\left\{q\leq X:\omega(q)>(\log_2 X)^2\right\}
            \ll\frac{X}{\log_2 X}
            =o(X).
        $$
    
        Moreover, for $\sqrt X\leq q\leq X$ and sufficiently large $X$, we have
        $$
            (\log_2 X)^2
            <
            \exp\left(\frac14
            \frac{\log_2 q\log_4 q}{\log_3 q}\right).
        $$
    
        Since the number of positive integers $q<\sqrt X$ is also $o(X)$, the hypothesis of Theorem~\ref{thm:general} holds on a set of positive integers of natural density one.
    
        For moduli $q$ whose prime factors all exceed $\log q$, the second hypothesis of Theorem~\ref{thm:general} holds. In particular, it holds for all sufficiently large prime $q$.
    \end{proof}

    For moduli $q$ whose prime factors all exceed $\log q$, Lemma~\ref{lem:large-divisors} gives
    $$
        1\geq\frac{\varphi(q)}q
        =\prod_{p\mid q}\left(1-\frac1p\right)
        \geq 1-\sum_{p\mid q,\ p>x}\frac1p
        =1+o(1).
    $$
    Thus, $\varphi(q)\sim q$, and compared with the bound~\eqref{eq:previous}, we obtain an improvement by a factor of $\dfrac{\log_2 q}{\log_3 q}$ for the entire class of moduli satisfying the condition in~\eqref{eq:previous}.

    The same improvement factor is obtained over Theorem~1.1 of~\cite[p.~2]{lps} for moduli satisfying the first hypothesis of Theorem~\ref{thm:general}.

    \begin{corollary}
        We have the bound
        $$
            P(q) \geq \varphi(q) \log q \, (\log_2 q)^{2 - o(1)},
            \qquad \substack{\text{for almost all }q\in\mathbb N,\ q\to\infty,\\
                           \text{and also for }q\in\mathbb N,\ q\to\infty,\\
                           d>1,\ d\mid q\ \Rightarrow\ d>\log q.}
        $$
    \end{corollary}

    \begin{proof}
        Since
        $$
            \frac{\log_4 q}{(\log_3 q)^2}=(\log_2 q)^{-o(1)},
            \qquad q\to\infty,
        $$
        it suffices to apply Corollary~\ref{cor:density}, absorbing the implied positive constants into the term $o(1)$ in the exponent.
    \end{proof}

\end{document}